\documentclass[11pt,reqno]{amsart}

\usepackage[T1]{fontenc}
\usepackage{lmodern}
\usepackage{amssymb,mathtools}
\usepackage[letterpaper,textwidth=6.0in,textheight=9.0in,centering]{geometry}
\usepackage[expansion=false]{microtype}
\usepackage{xcolor}
\definecolor{primary}{RGB}{18,58,108}
\usepackage{hyperref}
\hypersetup{
  colorlinks=true,
  linkcolor=primary,
  citecolor=primary,
  urlcolor=primary,
  pdftitle={Nonvanishing of Siegel Poincare Series of Arbitrary Degree},
  pdfsubject={Siegel modular forms and analytic number theory}
}

\allowdisplaybreaks[1]
\newtheorem{theorem}{Theorem}[section]
\newtheorem{proposition}[theorem]{Proposition}
\newtheorem{lemma}[theorem]{Lemma}
\numberwithin{equation}{section}

\newcommand{\Sp}{\mathrm{Sp}}
\newcommand{\SL}{\mathrm{SL}}
\newcommand{\GL}{\mathrm{GL}}
\newcommand{\Sym}{\mathrm{Sym}}
\newcommand{\tr}{\mathrm{tr}}
\newcommand{\ord}{\mathrm{ord}}
\newcommand{\Z}{\mathbb{Z}}
\newcommand{\Q}{\mathbb{Q}}
\newcommand{\R}{\mathbb{R}}
\newcommand{\C}{\mathbb{C}}
\newcommand{\Hh}{\mathbb{H}}

\title[Nonvanishing of Siegel Poincar\'e series]
      {Nonvanishing of Siegel Poincar\'e Series\\ of Arbitrary Degree}
      
      \author{Yujiao Jiang}

\address{Yujiao Jiang\\
    School of Mathematics and Statistics
    \\
    Shandong University
    \\
    Weihai
    \\
    Shandong 264209
    \\
    China}
\email{yujiaoj@sdu.edu.cn}

\author{Qizhi Zhang}

\address{Qizhi Zhang\\
    School of Mathematics and Statistics
    \\
    Shandong University
    \\
    Weihai
    \\
    Shandong 264209
    \\
    China}
\email{qzzhang@mail.sdu.edu.cn}

\date{}

\begin{document}

\begin{abstract}
Let \(n\ge2\) be an integer and let \(T\) be a positive definite
half-integral symmetric \(n\times n\) matrix. We prove that the Siegel
Poincar\'e series of weight \(k\) and index \(T\) on
\(\mathrm{Sp}_{2n}(\mathbb{Z})\) is nonzero for all sufficiently large even
\(k\) whenever \(\det T\le\exp(c_n\sqrt{k})\), where \(c_n>0\) depends only
on \(n\). For odd \(n\ge3\), this range extends to
\(\det T\le\exp(c'_n k)\), with \(c'_n>0\) depending only on \(n\),
whenever the \(2\)-adic valuation of \(\det T\) is at most \(1\) and the
odd part of \(\det(2T)\) is squarefree. For \(n=1\) and every even
\(k\ge16\), we prove that the \(m\)-th Poincar\'e series of weight \(k\) on
\(\mathrm{SL}_2(\mathbb{Z})\) is nonzero whenever the odd part of \(m\ge1\)
is at most \(\exp(k/50)\). The proofs construct cusp forms with nonzero
Fourier coefficients from Siegel Eisenstein series by iterating the theta
operator modulo an odd prime and taking linear combinations across weights
modulo powers of \(2\).
\end{abstract}

\maketitle

\section{Introduction}

Lehmer's conjecture \cite{Lehmer} asserts that the \(m\)-th Fourier
coefficient of the modular discriminant \(\Delta\) is nonzero for every
\(m\ge1\). This conjecture admits a natural formulation in terms of
Poincar\'e series. On \(\SL_2(\Z)\), for any even weight \(k\ge4\) and any
\(m\ge1\), unfolding the Petersson inner product shows that the \(m\)-th
Poincar\'e series of weight \(k\) is nonzero if and only if some cusp form
of weight \(k\) has nonzero \(m\)-th Fourier coefficient. Since \(\Delta\)
spans the space of cusp forms of weight \(12\) on \(\SL_2(\Z)\), Lehmer's
conjecture is equivalent to the nonvanishing of every Poincar\'e series of
weight \(12\) and positive index. More generally, Iwaniec
\cite[Ch.~3, Problem~3]{Iwaniec} asked: \emph{``Which Poincar\'e series do
not vanish identically?''} The same question extends naturally to Siegel
modular forms of higher degree on the symplectic groups
\(\Gamma_n=\Sp_{2n}(\Z)\).

To formulate the problem in arbitrary degree \(n\ge1\), let \(\Lambda_n^+\)
denote the set of positive definite half-integral symmetric \(n\times n\)
matrices (with diagonal entries in \(\Z\) and off-diagonal entries in
\(\tfrac12\Z\)), and let \(S_k(\Gamma_n)\) denote the space of Siegel cusp
forms of weight \(k\) on \(\Gamma_n=\Sp_{2n}(\Z)\). For \(T\in\Lambda_n^+\)
and even \(k\ge2n+2\), let \(P_{k,T}^{(n)}\in S_k(\Gamma_n)\) denote the
Siegel Poincar\'e series of weight \(k\) and index \(T\) defined in
\eqref{eq:poincare-def}; when \(n=1\), we write \(P_{k,m}^{(1)}\) for
\(P_{k,(m)}^{(1)}\). For the full modular group \(\Gamma_n\), one expects
the following even-weight variant of a conjecture of Das
\cite[Conjecture~5.5]{Das26}.

\medskip\noindent
\textbf{Conjecture A.} \emph{Let \(n\ge1\) and let \(k\ge2n+2\) be even.
If \(S_k(\Gamma_n)\ne\{0\}\), then \(P_{k,T}^{(n)}\ne0\) for every
\(T\in\Lambda_n^+\).}
\medskip

Das formulates his conjecture for \(k>n+1\) with \(nk\) even. Here we
restrict to the range of absolute convergence in \eqref{eq:poincare-def},
assume \(S_k(\Gamma_n)\ne\{0\}\) to exclude trivial spaces of cusp forms (such as
\(k=14\) for \(n=1\), or \(k=6,8\) for \(n=2\)), and require \(k\) to be
even. Evenness of \(k\) is necessary even when \(n\) is even and
\(S_k(\Gamma_n)\ne\{0\}\) (for example, \(n=2\) and \(k=35\)): if \(k\) is
odd and \(U\in\GL_n(\Z)\) satisfies \(U^tTU=T\) and \(\det U=-1\) (as
occurs for \(T=I_n\) with \(U=\operatorname{diag}(-1,1,\ldots,1)\)), then
substituting \(\gamma\mapsto\operatorname{diag}(U,(U^t)^{-1})\gamma\) in
\eqref{eq:poincare-def} gives
\(P_{k,T}^{(n)}=(\det U)^k P_{k,T}^{(n)}=-P_{k,T}^{(n)}=0\).

At a fixed weight, Conjecture~A remains open even for \(n=1\) and \(k=12\).
It is therefore natural to consider the weight aspect and ask, as
\(k\to\infty\) through even integers, for explicit ranges of indices
\(T\in\Lambda_n^+\) in which \(P_{k,T}^{(n)}\) is guaranteed not to vanish.
All previously known bounds in this direction grow at most polynomially with
\(k\).

\subsection{Previous results}\label{sec:previous}
In degree \(n=1\), previous bounds have relied on the Petersson formula
\cite[\S3.4]{Iwaniec}, which expresses the \(r\)-th Fourier coefficient
(\(r\ge1\)) of \(P_{k,m}^{(1)}\) as
\[
 \delta_{m,r}+2\pi(-1)^{k/2}\Bigl(\frac{r}{m}\Bigr)^{\frac{k-1}{2}}
 \sum_{c=1}^{\infty}\frac{S(m,r;c)}{c}\,
 J_{k-1}\!\Bigl(\frac{4\pi\sqrt{mr}}{c}\Bigr),
\]
where \(\delta_{m,r}\) is the Kronecker delta, \(S(m,r;c)\) is the
Kloosterman sum, and \(J_{k-1}\) is the Bessel function of the first kind.
Using estimates for Kloosterman sums and Bessel functions, Rankin
\cite{Rankin} proved in 1980 that \(P_{k,m}^{(1)}\ne0\) for all sufficiently
large even \(k\) whenever \(1\le m\le k^2\exp(-B\log k/\log\log k)\), for any
fixed \(B>4\log2\). More recently, Kimmel \cite{Kimmel} removed the factor
\(\exp(-B\log k/\log\log k)\), proving \(P_{k,m}^{(1)}\ne0\) for
\(1\le m\le (k-1)^2/(16\pi^2)\) and all sufficiently large even \(k\), and
Andersen, Donahey, and Ellingford \cite{ADE26} established the same bound for
every even \(k\ge16\). Extensions to Fuchsian groups and congruence subgroups
were given in \cite{LehnerPoincare,Mozzochi,Kimmel,ADE26}, and results on
nonvanishing in short intervals and on average were obtained in \cite{DG,CK}.

Arguments based on this expansion meet a natural barrier at \(m\asymp k^2\).
Taking \(r=m\) as in Rankin \cite{Rankin} compares the main term \(1\) with
the series over \(c\ge1\), where Weil's bound on the range \(c\ll m/k\)
gives an error of size \(m^{1/2}k^{-1}\) up to divisor and logarithmic
factors. For \(m\ge2\), Kimmel \cite{Kimmel} takes \(r=1\), so that
the term \(\delta_{m,r}\) vanishes. In the range \(4\pi\sqrt m\le k-1\),
he uses the rapid decay of \(J_{k-1}(4\pi\sqrt m/c)\) for \(c\ge2\)
to show that the \(c=1\) term dominates the sum of the remaining terms
for all sufficiently large \(k\).

In higher degree \(n\ge2\), explicit Fourier expansions of Siegel
Poincar\'e series involve matrix Kloosterman sums and Bessel functions of
matrix argument, making direct analytic estimates much more difficult. Two
indices \(T,T'\in\Lambda_n^+\) are \(\GL_n(\Z)\)-equivalent if
\(T'=U^tTU\) for some \(U\in\GL_n(\Z)\); for even \(k\), equivalent indices
define the same Poincar\'e series and have the same determinant. In degree
\(n=2\), Das and Sengupta \cite[Theorem~1.2]{DS12} used Maass lifts of
Jacobi Poincar\'e series to prove \(P_{k,T}^{(2)}\ne0\) for
\(\det T\ll_\varepsilon k^{2-\varepsilon}\) and all sufficiently large
even \(k\). Using the linearized Ikeda lift, they also obtained an
analogue of Rankin's range in even degree \(n=2g\) whenever
\((-1)^g\det(2T)\) is a fundamental discriminant
\cite[Proposition~6.1]{DS12}. For arbitrary degree
\(n\ge2\), Kowalski, Saha, and Tsimerman
\cite[Theorem~4]{KST11} proved that for each fixed \(T\in\Lambda_n^+\), the
\(T\)-th Fourier coefficient of \(P_{k,T}^{(n)}\) converges to a positive
limit as \(k\to\infty\) through even integers; thus \(P_{k,T}^{(n)}\ne0\)
for all sufficiently large even \(k\) depending on \(T\), although this does
not give a uniform range for \(T\) in terms of \(k\). Allowing \(T\) to vary
with \(k\) in arbitrary degree \(n\ge2\), Das \cite[Corollary~5.6]{Das26}
recently proved \(P_{k,T}^{(n)}\ne0\) for all sufficiently large even \(k\)
whenever a Minkowski-reduced representative \(T'\) in the
\(\GL_n(\Z)\)-equivalence class of \(T\) satisfies \(\tr(T')\le c_n^\ast k\),
where \(c_n^\ast>0\) depends only on \(n\). Because a reduced matrix
\(T'\in\Lambda_n^+\) has positive integer diagonal entries whose product is
\(\ll_n\det T'=\det T\) \cite[Ch.~I, \S2]{Klingen}, one has
\(\tr(T')\ll_n\det T\), so Das's result yields nonvanishing uniformly in the
linear range \(\det T\le C_n k\), where \(C_n>0\) depends only on \(n\).

\newpage
\subsection{Main results}
Our first theorem extends this linear bound in every degree \(n\ge2\).

\begin{theorem}\label{thm:all-degrees}
For each integer \(n\ge2\), there exist effective constants \(c_n>0\) and
\(k_0(n)\) such that, for every even integer \(k\ge k_0(n)\), one has
\(P_{k,T}^{(n)}\ne0\) for every \(T\in\Lambda_n^+\) satisfying
\begin{equation}\label{eq:subexp-bound}
 \det T\le\exp(c_n\sqrt{k}).
\end{equation}
\end{theorem}

In odd degrees \(n\ge1\), we obtain exponential ranges in the weight
\(k\). For \(T\in\Lambda_n^+\), put
\begin{equation}\label{eq:DT-def}
 D(T)=2^{2\lfloor n/2\rfloor}\det T.
\end{equation}
In even degree \(D(T)=\det(2T)\), while in odd degree
\(D(T)=\det(2T)/2\); in the latter case \(D(T)\) remains a positive
integer because \(2T\) reduces modulo \(2\) to an alternating matrix of
odd size. Write \(\ord_2\) for the \(2\)-adic valuation on \(\Q^\times\).

\begin{theorem}\label{thm:odd-degrees}
\leavevmode
\begin{enumerate}
\item[(i)] Let \(k\ge16\) be an even integer. Then \(P_{k,m}^{(1)}\ne0\)
for every integer
\(m\ge1\) whose odd part \(u\) satisfies
\begin{equation}\label{eq:odd-deg-1}
 u\le\exp(k/50).
\end{equation}
\item[(ii)] For each odd integer \(n\ge3\), there exist effective
constants \(c'_n>0\) and \(k_1(n)\) such that, for every even integer
\(k\ge k_1(n)\), one has \(P_{k,T}^{(n)}\ne0\) for every
\(T\in\Lambda_n^+\) such that the odd part of \(D(T)\) is squarefree,
\(\ord_2(\det T)\le1\), and
\begin{equation}\label{eq:odd-deg-n}
 \det T\le\exp(c'_n k).
\end{equation}
\end{enumerate}
\end{theorem}

In Theorem~\ref{thm:odd-degrees}(i), since \(u\le m\), we obtain
\(P_{k,m}^{(1)}\ne0\) for all integers \(1\le m\le\exp(k/50)\), improving the
quadratic bound \(1\le m\le(k-1)^2/(16\pi^2)\) of Section~\ref{sec:previous}
to an exponential bound for large even \(k\). Moreover, for each fixed
even weight \(k\ge16\) and every odd integer \(1\le u\le\exp(k/50)\), the theorem
gives \(P_{k,2^a u}^{(1)}\ne0\) simultaneously for all \(a\ge0\).
We have made no attempt to optimize the constant \(1/50\) in
\eqref{eq:odd-deg-1}.

In Theorem~\ref{thm:odd-degrees}(ii), the hypotheses on \(D(T)\) and
\(\ord_2(\det T)\) hold whenever either \(\det T\) or \(D(T)\) is a
squarefree integer. In particular, as \(t\) runs over the squarefree
integers in \([1,\exp(c'_n k)]\), the diagonal matrices
\(T=\operatorname{diag}(1,\ldots,1,t)\) have distinct determinants
\(\det T=t\) and hence yield \(\gg\exp(c'_n k)\) pairwise
\(\GL_n(\Z)\)-inequivalent indices with \(P_{k,T}^{(n)}\ne0\).

\subsection{Outline of the proofs}
Our proofs do not use the Fourier expansion of \(P_{k,T}^{(n)}\).
Unfolding the Petersson inner product shows that \(P_{k,T}^{(n)}\ne0\)
if and only if some cusp form in \(S_k(\Gamma_n)\) has nonzero
\(T\)-th Fourier coefficient. We construct such a form from Siegel
Eisenstein series by means of congruences. For \(T\in\Lambda_n^+\),
Siegel's formula expresses the \(T\)-th coefficient in terms of special
values of Dirichlet \(L\)-functions and local Siegel series and shows
that it is nonzero. The difficulty is to cancel all singular terms
while keeping the \(T\)-th coefficient nonzero modulo an odd prime
or a power of \(2\).

For Theorem~\ref{thm:all-degrees}, we start from a Siegel Eisenstein series
of fixed low weight and clear its denominators. Its Fourier coefficients
are then integers, and the \(T\)-th coefficient is nonzero and bounded
polynomially in \(\det T\). On Fourier expansions, the theta operator
multiplies the \(T\)-th coefficient by \(\det T\), so all singular terms
vanish. Following B\"ocherer and Nagaoka \cite{BN07}, we iterate the theta
operator modulo an odd prime \(p\) and multiply by a modular form of weight
\(p-1\) congruent to \(1\pmod p\) to reach weight \(k\). This produces a
cusp form of weight \(k\) whose \(T\)-th coefficient remains nonzero modulo
\(p\) whenever \(p\) divides neither \(\det T\) nor the initial \(T\)-th
coefficient. Covering all even weights \(k\) modulo \(p-1\) requires
\(p\ll\sqrt{k}\). The prime number theorem then gives a suitable prime
\(p\) whenever \(\det T\le\exp(c_n\sqrt{k})\).

To obtain the exponential ranges of Theorem~\ref{thm:odd-degrees}, we work
instead modulo \(2^d\) with \(d\asymp_n k\). In odd degree, Siegel's
formula expresses the \(T\)-th Fourier coefficient of the normalized
Eisenstein series, up to a fixed power of \(2\), as a divisor sum when
\(n=1\) and as a finite product of local Siegel polynomials when \(n\ge3\). On a congruence subgroup whose level is
a fixed power of \(2\), we first cancel all singular terms of the
Eisenstein series at infinity. We then multiply by the \(j\)-th power
of an auxiliary form, choosing the initial weight so that the product
has weight \(k\). We take a linear combination of the traces to
\(\Gamma_n\) for \(d\) consecutive values of \(j\). This yields a cusp
form in \(S_k(\Gamma_n)\) whose coefficients at the relevant indices
agree with those of the normalized Eisenstein series of weight \(k\)
modulo a power of \(2\) with exponent \(d-O_n(1)\). We show that the
\(2\)-adic valuations of these Eisenstein coefficients are strictly
smaller than this exponent.
In degree one we first treat odd indices. The Hecke relations and a
result of Newton and Thorne \cite{NewTho21} then allow us to multiply
the index by an arbitrary power of \(2\).

\subsection{Organization and notation}
Section~\ref{sec:prelim} reviews Siegel modular forms and the Fourier
coefficients of Siegel Eisenstein series. Section~\ref{sec:all-degrees} proves
Theorem~\ref{thm:all-degrees} by iterating the theta operator modulo an odd
prime \(p\). Sections~\ref{sec:one-two} and~\ref{sec:high-two} establish
congruences modulo powers of \(2\) in degree one and in odd degrees
\(n\ge3\) to prove Theorem~\ref{thm:odd-degrees}(i) and~(ii), respectively.

Throughout the paper, the letters \(p\) and \(\ell\) denote primes. We
write \(\Z_{(p)}\) for the ring of rational numbers with denominator
coprime to \(p\), and \(\ord_p\) for the \(p\)-adic valuation on
\(\Q^\times\) normalized by \(\ord_p(p)=1\) (with \(\ord_p(0)=\infty\)).
For an integer \(a\ge1\), the notation \(p^a\parallel m\) means that
\(p^a\mid m\) and \(p^{a+1}\nmid m\) (written \(p\parallel m\) when
\(a=1\)). For an integer \(m\ge1\), we put
\(\sigma_j(m)=\sum_{d\mid m}d^j\). We use the standard asymptotic notation
\(O\), \(\ll\), \(\gg\), and \(\asymp\), where subscripts indicate the
parameters on which the implied constants may depend.

\section{Preliminaries}\label{sec:prelim}

\subsection{The Petersson inner product and Poincar\'e series}
For basic facts about Siegel modular forms, we refer to Klingen
\cite[Ch.~II]{Klingen}. For \(n\ge1\), let \(\Hh_n\) denote the Siegel upper
half-space of symmetric complex \(n\times n\) matrices \(Z=X+iY\) with
positive definite imaginary part \(Y>0\), and put \(e(z)=\exp(2\pi iz)\).
For \(g=\bigl(\begin{smallmatrix} A&B\\ C&D\end{smallmatrix}\bigr)
\in\Sp_{2n}(\R)\), the action on \(\Hh_n\) and the slash operator of
weight \(k\) are given by
\[
 g\langle Z\rangle=(AZ+B)(CZ+D)^{-1},\qquad
 (F|_k g)(Z)=j(g,Z)^{-k}F(g\langle Z\rangle),
\]
where \(j(g,Z)=\det(CZ+D)\) is the automorphy factor. For \(n=1\)
we extend the slash operator to \(g\in\GL_2^+(\R)\) by
\(f|_k g=f|_k\bigl((\det g)^{-1/2}g\bigr)\).
We omit the weight when it is clear.

Let \(\Sym_n(\Z)\) denote
the lattice of symmetric \(n\times n\) integer matrices, and let
\(\Lambda_n\) denote its dual lattice under the pairing
\((T,S)\mapsto\tr(TS)\); thus \(\Lambda_n\) consists of all half-integral
symmetric \(n\times n\) matrices, and we write \(\Lambda_n^{\ge0}\) and
\(\Lambda_n^+\) for its positive semidefinite and positive definite
subsets, respectively.

A Siegel modular form of weight \(k\in\Z\) on \(\Gamma_n\) is a holomorphic
function \(F\colon\Hh_n\to\C\) satisfying
\(F(\gamma\langle Z\rangle)=j(\gamma,Z)^k F(Z)\) for all
\(\gamma\in\Gamma_n\) (and holomorphic at \(\infty\) when \(n=1\)). Write
\(M_k(\Gamma_n)\) for the space of Siegel modular forms of weight \(k\) on
\(\Gamma_n\). Every \(F\in M_k(\Gamma_n)\) admits a Fourier expansion
\[
 F(Z)=\sum_{T\in\Lambda_n^{\ge0}} a(F;T)\,e(\tr(TZ))
\]
(with \(a(F;m)=a(F;(m))\) when \(n=1\)), and belongs to the subspace
\(S_k(\Gamma_n)\) of cusp forms if and only if \(a(F;T)=0\) for every
singular \(T\in\Lambda_n^{\ge0}\). For \(U\in\GL_n(\Z)\) and
\(F\in M_k(\Gamma_n)\), applying
\(\operatorname{diag}(U,(U^t)^{-1})\in\Gamma_n\) gives
\(a(F;U^tTU)=(\det U)^k a(F;T)\).

For a subring \(A\subseteq\C\), put
\begin{align*}
 M_k(\Gamma_n;A)
   &=\{F\in M_k(\Gamma_n): a(F;T)\in A
                       \text{ for every }T\in\Lambda_n^{\ge0}\},\\
 S_k(\Gamma_n;A)&=S_k(\Gamma_n)\cap M_k(\Gamma_n;A).
\end{align*}
For each prime \(p\), fix an extension of \(\ord_p\) to \(\overline{\Q}\).
For a formal Fourier expansion \(A\) with algebraic coefficients supported
on \(M^{-1}\Lambda_n^{\ge0}\) for some integer \(M\ge1\), put
\[
 \ord_p(A)=\inf_T\ord_p(a(A;T)).
\]
We write \(A\equiv B\pmod{p^d}\) if \(\ord_p(A-B)\ge d\).
Products are well defined since, in a common lattice of indices, only
finitely many \(S\) satisfy \(0\le S\le T\) for a given \(T\).

For a congruence subgroup we use the Fourier expansion at infinity.
We write \(\Gamma_0(2)\) for the subgroup of \(\SL_2(\Z)\) consisting
of matrices with even lower left entry.

If \(\Gamma'\) has finite index in \(\Gamma_n\), we define the trace of
\(F\in M_k(\Gamma')\) from \(\Gamma'\) to \(\Gamma_n\) by
\[
 \operatorname{Tr}(F)=\sum_{\gamma\in\Gamma'\backslash\Gamma_n}F|_k\gamma .
\]

Let \(\Gamma_{n,\infty}^{\mathrm{tr}}\subset\Gamma_n\) denote the subgroup
of matrices \(\pm\bigl(\begin{smallmatrix}I_n&B\\0&I_n\end{smallmatrix}\bigr)\)
with \(B\in\Sym_n(\Z)\). For \(T\in\Lambda_n^+\) and even \(k\ge2n+2\), the
Siegel Poincar\'e series of weight \(k\) and index \(T\) is defined by
\begin{equation}\label{eq:poincare-def}
 P_{k,T}^{(n)}(Z)=
 \sum_{\gamma\in\Gamma_{n,\infty}^{\mathrm{tr}}\backslash\Gamma_n}
 j(\gamma,Z)^{-k}\, e\bigl(\tr(T\,\gamma\langle Z\rangle)\bigr).
\end{equation}
Writing \(X=(x_{ab})\) and \(Y=(y_{ab})\) for \(Z=X+iY\in\Hh_n\), we
define the Petersson inner product on \(S_k(\Gamma_n)\) by
\[
 \langle F,G\rangle
 =\int_{\Gamma_n\backslash\Hh_n}
 F(Z)\overline{G(Z)}(\det Y)^k\,\frac{dX\,dY}{(\det Y)^{n+1}},
 \qquad dX\,dY=\prod_{a\le b}dx_{ab}\,dy_{ab}.
\]

\begin{lemma}\label{lem:unfolding}
Let \(n\ge 1\), let \(k\ge 2n+2\) be an even integer, and let
\(T\in\Lambda_n^+\). The series \eqref{eq:poincare-def} converges
absolutely and defines an element \(P_{k,T}^{(n)}\in S_k(\Gamma_n)\).
Moreover, there exists a constant \(c_{n,k}>0\) depending only on \(n\)
and \(k\) such that
\[
 \big\langle F,P_{k,T}^{(n)}\big\rangle
 = c_{n,k}\,(\det T)^{-k+\frac{n+1}{2}}\,a(F;T)
 \qquad\text{for every }F\in S_k(\Gamma_n).
\]
In particular, \(P_{k,T}^{(n)}=0\) if and only if \(a(F;T)=0\) for
every \(F\in S_k(\Gamma_n)\).
\end{lemma}

\begin{proof}
See Klingen \cite[Ch.~III, \S6]{Klingen}; the equivalence follows by
taking \(F=P_{k,T}^{(n)}\).
\end{proof}

\subsection{Fourier coefficients of Siegel Eisenstein series}
The Siegel parabolic subgroup of \(\Gamma_n\) consists of the elements
with lower left block zero, namely
\[
 \Gamma_{n,0}
 =\left\{\begin{pmatrix}U&US\\0&(U^t)^{-1}\end{pmatrix}:
       U\in\GL_n(\Z),\ S\in\Sym_n(\Z)\right\}.
\]
For even \(s>n+1\), the series
\[
 E_s^{(n)}(Z)=\sum_{\gamma\in\Gamma_{n,0}\backslash\Gamma_n} j(\gamma,Z)^{-s}
\]
converges absolutely to a form in \(M_s(\Gamma_n)\) with constant
term \(1\)~\cite[Ch.~II, \S5]{Klingen}. In particular, for every even
\(k\ge16\), the product \(\Delta E_{k-12}^{(1)}\) is a nonzero element
of \(S_k(\SL_2(\Z))\).

For \(T\in\Lambda_n^+\) and even \(n\), write
\[
 (-1)^{n/2}\det(2T)=\mathfrak d_T f_T^2,\qquad f_T\in\Z_{\ge1},
\]
where \(\mathfrak d_T\) is the fundamental discriminant of
\(\Q(\sqrt{(-1)^{n/2}\det(2T)})\), with \(\mathfrak d_T=1\) when
\((-1)^{n/2}\det(2T)\) is a square. Thus \(D(T)=|\mathfrak d_T|f_T^2\).
The associated primitive quadratic character of conductor
\(|\mathfrak d_T|\) is given by the Kronecker symbol
\(\chi_T(a)=\bigl(\frac{\mathfrak d_T}{a}\bigr)\)
\cite[Ch.~5, (9)]{Davenport}; when \(\mathfrak d_T=1\), this is the
trivial character of conductor \(1\) and \(L(z,\chi_T)=\zeta(z)\). Put
\[
 Z_n(s)=\zeta(1-s)\prod_{j=1}^{\lfloor n/2\rfloor}\zeta(1+2j-2s),
 \qquad
 C(T)=
 \begin{cases}
 f_T^2,&n\text{ even},\\
 D(T),&n\text{ odd}.
 \end{cases}
\]
For \(T\in\Lambda_n^+\) we use the Fourier coefficient formula in the
normalization of Nagaoka and Takemori \cite[\S2.3, (2.1)]{NT17},
\begin{equation}\label{eq:eisenstein-full-rank}
 a(E_s^{(n)};T)
 =\frac{1}{Z_n(s)}
   \prod_{\ell\mid C(T)}
       F_\ell(T,\ell^{s-n-1})
   \begin{cases}
    2^{n/2} L(1+n/2-s,\chi_T),& n\text{ even},\\
    2^{(n+1)/2},& n\text{ odd}.
   \end{cases}
\end{equation}
As Nagaoka and Takemori explain immediately after (2.1) in \cite{NT17},
the polynomial \(F_\ell(T,X)\) is Shimura's polynomial \(g_T(X)\)
in \cite[Theorem~13.6]{Shimura97} with \(K=F=\Q_\ell\), \(\varepsilon'=1\),
and \(r=n\). In particular, \(F_\ell(T,X)\in\Z[X]\) and
\(F_\ell(T,0)=1\).

Write \(\oplus\) for the block-diagonal direct sum of square matrices and
\(0_m\) for the \(m\times m\) zero matrix. For \(j\ge2\) and
\(F\in M_s(\Gamma_j)\), Siegel's \(\Phi\)-operator
\(\Phi\colon M_s(\Gamma_j)\to M_s(\Gamma_{j-1})\) is defined for
\(W\in\Hh_{j-1}\) by \cite[Ch.~II, \S5, (1) and (3)]{Klingen}
\begin{equation}\label{eq:phi}
 (\Phi F)(W)=\lim_{\lambda\to\infty}F(W\oplus i\lambda),
 \qquad a(\Phi F;S)=a(F;S\oplus0_1)\quad (S\in\Lambda_{j-1}^{\ge0}).
\end{equation}
The same limit and coefficient formula apply to forms on congruence
subgroups, with \(S\) in the corresponding lattice of fractional indices.
Siegel's \(\Phi\)-operator reduces the Fourier coefficients of
\(E_s^{(n)}\) at singular indices to positive definite indices in smaller
degree.

\begin{lemma}\label{lem:eisenstein-ranks}
Let \(n\ge2\), let \(s>n+1\) be even, and let \(T\in\Lambda_n^{\ge0}\) have
rank \(0<\rho<n\). There exist \(U\in\GL_n(\Z)\) and \(T_1\in\Lambda_\rho^+\)
such that \(U^tTU=T_1\oplus0_{n-\rho}\). For any such \(T_1\),
\begin{equation}\label{eq:eisenstein-rank-reduction}
 a(E_s^{(n)};T)=a(E_s^{(\rho)};T_1).
\end{equation}
\end{lemma}

\begin{proof}
Since \(\Z^n/(\ker T\cap\Z^n)\) is torsion-free, \(\ker T\cap\Z^n\) is a
direct summand of \(\Z^n\). Choose a \(\Z\)-basis of \(\Z^n\) whose last
\(n-\rho\) vectors form a basis of \(\ker T\cap\Z^n\), and let
\(U\in\GL_n(\Z)\) be the matrix with these basis vectors as columns. Then
\(U^tTU=T_1\oplus0_{n-\rho}\) with \(T_1\in\Lambda_\rho^+\), and
\(a(E_s^{(n)};T)=a(E_s^{(n)};U^tTU)\) since \(s\) is even. By Klingen
\cite[Ch.~II, \S5, proof of Proposition~8]{Klingen},
\(\Phi E_s^{(j)}=E_s^{(j-1)}\) for even \(s>j+1\); applying \(\Phi\)
successively \(n-\rho\) times gives \eqref{eq:eisenstein-rank-reduction}.
\end{proof}

We normalize the Eisenstein series by
\[
 \widetilde E_s^{(n)}=Z_n(s)E_s^{(n)}.
\]
Its constant term is \(Z_n(s)\). Let \(T\in\Lambda_n^{\ge0}\) have rank
\(\rho>0\), and take \(T_1\) as in Lemma~\ref{lem:eisenstein-ranks} if
\(\rho<n\), or \(T_1=T\) if \(\rho=n\). By
\eqref{eq:eisenstein-full-rank} in degree \(\rho\) and
\eqref{eq:eisenstein-rank-reduction},
\begin{equation}\label{eq:normalized-ranks}
\begin{aligned}
 a(\widetilde E_s^{(n)};T)
 &=\frac{Z_n(s)}{Z_\rho(s)}
   \prod_{\ell\mid C(T_1)}
       F_\ell(T_1,\ell^{s-\rho-1})\\[-2pt]
 &\qquad{}\times
   \begin{cases}
     2^{(\rho+1)/2},&\rho\text{ odd},\\
     2^{\rho/2}L(1-(s-\rho/2),\chi_{T_1}),&\rho\text{ even}.
   \end{cases}
\end{aligned}
\end{equation}
The ratio \(Z_n(s)/Z_\rho(s)\) equals \(1\) at full rank \(\rho=n\). At
every positive rank it is the product
\[
 \frac{Z_n(s)}{Z_\rho(s)}
 =\prod_{j=\lfloor \rho/2\rfloor+1}^{\lfloor n/2\rfloor}
        \zeta(1-2(s-j)).
\]
Since \(s>n+1\ge\rho+1\), each polynomial \(F_\ell(T_1,X)\) in
\eqref{eq:normalized-ranks} is evaluated at \(X=\ell^{s-\rho-1}\in\ell\Z\).

\subsection{Denominators and interpolation}

\begin{lemma}\label{lem:common-den}
For every even integer \(s>n+1\), there is an explicit positive
integer \(Q_s\) depending only on \(s\) such that
\[
 Q_s E_s^{(n)}\in M_s(\Gamma_n;\Z),\qquad 2^{\ord_2(Q_s)}\le s.
\]
\end{lemma}

\begin{proof}
See Siegel \cite[p.~4, Satz and the following paragraph]{Sie64}.
\end{proof}

\begin{lemma}\label{lem:zeta-two}
For every even integer \(m\ge2\), the \(m\)-th Bernoulli number
\(B_m\) satisfies
\[
 \zeta(1-m)=-\frac{B_m}{m},\qquad \ord_2(B_m)=-1.
\]
\end{lemma}

\begin{proof}
See Washington \cite[Theorems~4.2 and~5.10]{Washington}.
\end{proof}

We use the next lemma in Sections~\ref{sec:one-two} and~\ref{sec:high-two}
to combine traces of weight \(k\) modulo \(2^d\).

\begin{lemma}\label{lem:interpolate}
Let \(\mathcal J\) consist of \(d\ge1\) consecutive positive integers.
There are integers \(c_j\), \(j\in\mathcal J\), such that
\[
 \sum_{j\in\mathcal J}c_j X^j\equiv 1\pmod{(X-1)^d}
 \qquad\text{in }\Z[X].
\]
In particular, if \(X\) is a Fourier series with \(\ord_2(X-1)\ge1\),
then \(\sum_{j\in\mathcal J}c_j X^j\equiv1\pmod{2^d}\).
\end{lemma}

\begin{proof}
For \(a=\min\mathcal J\), truncate the binomial expansion of \(X^{-a}\)
at \(X=1\) to obtain
\[
 X^a\sum_{h=0}^{d-1}\binom{a+h-1}{h}(1-X)^h
 \equiv1\pmod{(X-1)^d}.\qedhere
\]
\end{proof}

\section{Proof of Theorem~\ref{thm:all-degrees}}\label{sec:all-degrees}

The theta operator annihilates the singular terms of a Fourier expansion.
We first record how its iterates modulo \(p\) give rise to cusp forms
of prescribed weight.

\begin{lemma}\label{lem:theta-iter}
Let \(n\ge1\) and let \(p\ge n+3\) be prime. For integers \(s,r\ge1\)
and \(t\ge0\), put
\[
 k=s+r(p+1)+t(p-1).
\]
For every \(F\in M_s(\Gamma_n;\Z_{(p)})\)
there exists \(G\in S_k(\Gamma_n;\Z_{(p)})\) such that
\begin{equation}\label{eq:theta-iter}
 a(G;T)\equiv(\det T)^r a(F;T)\pmod{p\Z_{(p)}}
 \qquad(T\in\Lambda_n^+).
\end{equation}
\end{lemma}

\begin{proof}
The theta operator acts on Fourier expansions by
\[
 \Theta H=\sum_{T\in\Lambda_n^{\ge0}}(\det T)\,a(H;T)e(\tr(TZ)).
\]
Starting with \(H_0=F\), we apply the theorem of B\"ocherer and Nagaoka
\cite[Theorem~4]{BN07}, in the form stated in \cite[Theorem~2.1]{NT17},
successively to obtain
\[
 H_j\in S_{s+j(p+1)}(\Gamma_n;\Z_{(p)}),\qquad
 H_j\equiv\Theta H_{j-1}\pmod p\quad(1\le j\le r).
\]
It follows that \(a(H_r;T)\equiv(\det T)^r a(F;T)\pmod p\).
By \cite[Theorem~1]{BN07}, there exists
\(\Psi\in M_{p-1}(\Gamma_n;\Z_{(p)})\) with \(\Psi\equiv1\pmod p\).
Hence \(G=H_r\Psi^t\) has weight \(k\) and satisfies \eqref{eq:theta-iter}.
\end{proof}

For the rest of this section fix \(n\ge2\). With \(Q_s\) as in Lemma~\ref{lem:common-den}, put
\begin{equation}\label{eq:s0-def}
 s_0=\begin{cases}
 n+2,&n\text{ even},\\
 n+3,&n\text{ odd},
 \end{cases}
 \qquad F=Q_{s_0}E_{s_0}^{(n)}\in M_{s_0}(\Gamma_n;\Z).
\end{equation}

To apply Lemma~\ref{lem:theta-iter} at a given \(T\in\Lambda_n^+\),
we seek a prime \(p\ge n+3\) such that \(k-s_0=r(p+1)+t(p-1)\)
for some integers \(r\ge1\), \(t\ge0\) and \(p\nmid D(T)a(F;T)\).
We shall see that every prime in a suitable interval satisfies the
weight condition. The next estimate bounds the product of the
primes excluded by the second condition.

\begin{proposition}\label{prop:base-positivity}
For every \(T\in\Lambda_n^+\), the integer \(a(F;T)\) satisfies
\[
 1\le |a(F;T)|\ll_n (\det T)^{s_0},
\]
where the implied constant is effective.
\end{proposition}

\begin{proof}
Since \(s_0>n+1\), each local factor in
\eqref{eq:eisenstein-full-rank} satisfies
\[
 F_\ell(T,\ell^{s_0-n-1})\equiv F_\ell(T,0)=1\pmod\ell.
\]
As \(Z_n(s_0)\ne0\) by Lemma~\ref{lem:zeta-two}, this proves
nonvanishing in odd degree. In even degree it remains to show that
\(L(1-m_0,\chi_T)\ne0\), where \(m_0=s_0-n/2>1\).
If \(\mathfrak d_T=1\), then \(4\mid n\) and \(m_0\) is even, so
\(L(1-m_0,\chi_T)=\zeta(1-m_0)\ne0\) by Lemma~\ref{lem:zeta-two}.
Otherwise \(\chi_T(-1)=(-1)^{m_0}\), so both gamma factors in the
functional equation \cite[Ch.~9, (13)--(14)]{Davenport} are finite
and nonzero at \(s=m_0\). Thus \(L(1-m_0,\chi_T)\ne0\) by the
absolutely convergent Euler product for \(L(m_0,\chi_T)\).
In all cases \(a(F;T)\) is therefore a nonzero integer by
Lemma~\ref{lem:common-den}.

By Andrianov and Zhuravlev \cite[Ch.~2, Theorem~3.5]{AZ},
\[
 |a(F;T)|\le \gamma_F(\det T)^{s_0},
\]
where \(\gamma_F\) depends only on \(F\), hence only on \(n\) by
\eqref{eq:s0-def}.
\end{proof}

\begin{proof}[Proof of Theorem~\ref{thm:all-degrees}]
For sufficiently large even \(k\), put \(X=\sqrt{2(k-s_0)+1}\).
Let \(p\) be a prime with \(n+3\le p\le X\). Since \(k-s_0\) is even, we can
choose \(1\le r\le(p-1)/2\) with \(2r\equiv k-s_0\pmod{p-1}\).
Then \(r(p+1)\le(p^2-1)/2\le k-s_0\), so \(k-s_0=r(p+1)+t(p-1)\)
for some integer \(t\ge0\).

Set \(c_n=1/(4(s_0+1))\). For \(T\) as in \eqref{eq:subexp-bound},
\eqref{eq:DT-def} and Proposition~\ref{prop:base-positivity} give
\[
 \log\bigl(D(T)|a(F;T)|\bigr)
 \le (s_0+1)\log\det T+O_n(1)
 \le \tfrac14\sqrt k+O_n(1).
\]
On the other hand, the effective prime number theorem gives
\[
 \sum_{n+3\le p\le X}\log p\sim X\sim\sqrt{2k}.
\]
The estimates are uniform in \(T\), so we may choose \(k_0(n)\)
effectively such that for \(k\ge k_0(n)\),
\[
 \sum_{n+3\le p\le X}\log p
 >\tfrac12\sqrt{k}>\log\bigl(D(T)|a(F;T)|\bigr).
\]
The product of these primes cannot divide \(D(T)a(F;T)\).
Hence there is a prime \(p\) with
\begin{equation}\label{eq:p-upper-sqrt}
 n+3\le p\le X,\qquad p\nmid D(T)a(F;T).
\end{equation}

For this choice of \(p\), Lemma~\ref{lem:theta-iter} gives
\(G\in S_k(\Gamma_n;\Z_{(p)})\) with
\[
 a(G;T)\equiv(\det T)^r a(F;T)\not\equiv0\pmod{p\Z_{(p)}},
\]
by \eqref{eq:DT-def} and \eqref{eq:p-upper-sqrt}. Hence
\(P_{k,T}^{(n)}\ne0\) by Lemma~\ref{lem:unfolding}.
\end{proof}

\section{An exponential range in degree one}\label{sec:one-two}

For even \(s\ge4\), the normalized Eisenstein series of degree one
has the Fourier expansion \cite[Theorem~4.5.1]{DS}
\[
 A_s(z):=\frac12\widetilde E_s^{(1)}(z)
 =-\frac{B_s}{2s}+\sum_{m\ge1}\sigma_{s-1}(m)q_z^m,
 \qquad q_z=e^{2\pi iz}.
\]

\subsection{Trace and interpolation}

We first construct a cusp form whose coefficients at all odd indices
agree with those of \(A_k\) modulo a high power of \(2\).

\begin{proposition}\label{prop:elliptic-two}
For every even integer \(k\ge32\), there exists
\(G\in S_k(\SL_2(\Z);\Z_{(2)})\) such that
\[
 a(G;u)\equiv\sigma_{k-1}(u)\pmod{2^{\lfloor k/16\rfloor}}
 \qquad\text{for every odd }u\ge1.
\]
\end{proposition}

\begin{proof}
Put \(d=\lfloor k/16\rfloor\). To remove the constant term at
\(\infty\) without altering the coefficients at odd indices, set
\(F_s(z)=A_s(z)-A_s(2z)\) for even \(s\ge4\).
By \cite[Theorem~4.5.2]{DS}, with both characters trivial of conductor
\(1\) and \(t=1,2\), we have \(F_s\in M_s(\Gamma_0(2))\).
For \(u\ge1\) odd and \(a\ge0\),
\begin{equation}\label{eq:oddcoeff}
 a(F_s;2^a u)=2^{a(s-1)}\sigma_{s-1}(u).
\end{equation}
Thus for \(s>d\), \eqref{eq:oddcoeff} gives
\begin{equation}\label{eq:odd-part}
 F_s(z)\equiv
 \sum_{\substack{u\ge1\\u\ \mathrm{odd}}}\sigma_{s-1}(u)q_z^u
 \pmod{2^d}.
\end{equation}

At the cusp \(0\), the identity \(A_s(-1/z)=z^s A_s(z)\) gives
\[
 (F_s|_s W_2)(z)=2^{s/2}A_s(2z)-2^{-s/2}A_s(z),\qquad
 W_2=\begin{pmatrix}0&-1\\2&0\end{pmatrix}.
\]
The constant term is \(-\frac{B_s}{2s}(2^{s/2}-2^{-s/2})\ne0\).
We therefore use Serre's form \(J\in M_4(\Gamma_0(2))\)
\cite[p.~226]{Serre73}. With \(E_4=240A_4\), we have
\[
 J=E_4(z)-16E_4(2z)\equiv1\pmod2,\qquad
 J|_4W_2=4\bigl(E_4(2z)-E_4(z)\bigr)=-960F_4.
\]
Thus \(J\) vanishes at \(0\), since \(F_4\) vanishes at \(\infty\).
For \(j\ge1\) with \(s=k-4j\ge4\), the product \(H_j=F_sJ^j\)
has weight \(k\) and vanishes at both cusps.

To compute its trace, let
\(S=\bigl(\begin{smallmatrix}0&-1\\1&0\end{smallmatrix}\bigr)\)
and \(U=\bigl(\begin{smallmatrix}1&1\\0&1\end{smallmatrix}\bigr)\).
The three cosets in \(\Gamma_0(2)\backslash\SL_2(\Z)\) are represented
by \(I_2,S,SU\), so
\[
 G_j=\operatorname{Tr}(H_j)
     =H_j+H_j|_k S+H_j|_k SU\in S_k(\SL_2(\Z)).
\]
Since \(W_2=S\operatorname{diag}(2,1)\), we have
\((H_j|_k S)(z)=2^{-k/2}(H_j|_k W_2)(z/2)\).
Adding \((H_j|_k SU)(z)=(H_j|_k S)(z+1)\) cancels the odd powers of
\(q_z^{1/2}\) and doubles the coefficients of the even powers. With
\(U_2(\sum_m b_m q_z^m)=\sum_m b_{2m}q_z^m\), we recover Serre's
trace formula \cite[Lemma~7]{Serre73}
\[
 G_j=H_j+2^{1-k/2}U_2\bigl((F_s|_sW_2)(J|_4W_2)^j\bigr).
\]
By \eqref{eq:oddcoeff}, \(F_4\) has integral coefficients, so
\((J|_4W_2)^j=(-960)^j F_4^j\) is divisible by \(2^{6j}\).
Combining the formula for \(F_s|_sW_2\) with
\(\ord_2(A_s)=-2-\ord_2(s)\) from Lemma~\ref{lem:zeta-two}, we obtain
\[
 \ord_2(G_j-H_j)\ge 1-k/2+6j-s/2-2-\ord_2(s)
 =k-2s-1-\ord_2(s).
\]

For interpolation, let \(\mathcal J\) consist of the \(d\) consecutive
integers \(j\) with \(2d\le s=k-4j<6d\). All are positive since \(k\ge16d\).
For \(j\in\mathcal J\), we have \(s\le6d-2\) and \(\ord_2(s)\le s/2\),
whence \(\ord_2(G_j-H_j)\ge16d-5s/2-1\ge d\).
Since \(s>d\), expanding \(\sigma_{s-1}(u)\) in \eqref{eq:odd-part} gives
\[
 G_j\equiv H_j\equiv\sum_{u\ \mathrm{odd}}q_z^u
        \sum_{t\mid u}t^{k-1}(t^{-4}J)^j\pmod{2^d}.
\]
For each odd \(t\) we have \(t^{-4}J\equiv1\pmod2\). Applying
Lemma~\ref{lem:interpolate} with the same coefficients \(c_j\) for
all \(t\), we obtain
\[
 G=\sum_{j\in\mathcal J}c_jG_j
 \equiv\sum_{u\ \mathrm{odd}}\sigma_{k-1}(u)q_z^u\pmod{2^d}.
\]
Each \(G_j\) has rational coefficients by the trace formula. The
congruence therefore gives \(G\in S_k(\SL_2(\Z);\Z_{(2)})\).
\end{proof}

\subsection{Proof of Theorem~\ref{thm:odd-degrees}(i)}
Write \(m=2^a u\) with \(a\ge0\) and \(u\ge1\) odd. We first find a
cusp form with nonzero \(u\)-th coefficient. For \(u=1\) we may take
\(\Delta E_{k-12}^{(1)}\).

Suppose that \(u\ge3\). Then \eqref{eq:odd-deg-1} implies \(k\ge32\).
Since \(k-1\) is odd, \(\ord_2(x^{k-1}-1)=\ord_2(x-1)\) for every
integer \(x>1\). Applying this identity with \(x=\ell^{b+1}\) and
\(x=\ell\) for each \(\ell^b\parallel u\), we obtain
\(\ord_2\sigma_{k-1}(u)=\ord_2\sigma_1(u)\).
For \(d=\lfloor k/16\rfloor\), we have
\[
 \sigma_1(u)\le\sum_{\substack{1\le j\le u\\ j\ \mathrm{odd}}}j
 =\left(\frac{u+1}{2}\right)^2
 \le\frac{u^2}{2}\le\frac{e^{k/25}}2<2^d
\]
since \(16/25<\log2\). Thus \(\ord_2\sigma_{k-1}(u)<d\), and
Proposition~\ref{prop:elliptic-two} gives the required form.

Since the normalized Hecke eigenforms span \(S_k(\SL_2(\Z))\)
\cite[Theorem~6.15]{Iwaniec}, we may choose one such form \(f\) with
\(a(f;u)\ne0\).
Let \(\alpha,\beta\) be the roots of \(X^2-a(f;2)X+2^{k-1}\).
Newton and Thorne \cite[p.~62]{NewTho21}
show that \(\alpha/\beta\) is not a root of unity. In particular,
\(\alpha\ne\beta\). The Hecke relations \cite[\S6.4]{Iwaniec} now give
\[
 a(f;m)=a(f;u)\,\frac{\alpha^{a+1}-\beta^{a+1}}{\alpha-\beta}\ne0 .
\]
The assertion follows from Lemma~\ref{lem:unfolding}. \qed

\section{An exponential range in higher odd degrees}\label{sec:high-two}

In degree one \(F_s\) vanishes at \(\infty\) and \(J\) at \(0\).
To extend Proposition~\ref{prop:elliptic-two} to higher odd degrees,
we construct \(F_s\) and \(J\) so that at every rational boundary
component of degree \(n-1\) at least one of them vanishes.

\begin{proposition}\label{prop:two-high}
For each odd \(n\ge3\) there are effective constants
\(\eta_n>0\) and \(k_2(n)\ge2n+2\) such that, for every even \(k\ge k_2(n)\),
there exists \(G\in S_k(\Gamma_n;\Z_{(2)})\) satisfying
\[
 a(G;T)\equiv a(\widetilde E_k^{(n)};T)
             \pmod{2^{\lfloor\eta_n k\rfloor}}
\]
for every \(T\in\Lambda_n^+\) with \(\ord_2(\det T)\le1\).
\end{proposition}

\subsection{Removing the singular terms}
Fix an odd \(n\ge3\). Since \(\det(2T)=2^n\det T\), the condition
\(\ord_2(\det T)\le1\) is equivalent to
\[
 P\nmid\det(2T),\qquad P=2^{n+2}.
\]
This excludes all singular indices. For even \(s>n+1\), put
\[
 F_s(Z)=\sum_{\substack{T\in\Lambda_n^+\\P\nmid\det(2T)}}
       a(\widetilde E_s^{(n)};T)e(\tr(TZ)).
\]
For every \(T\) in this sum, \eqref{eq:eisenstein-full-rank} gives
\[
 a(F_s;T)=a(\widetilde E_s^{(n)};T)
 =2^{(n+1)/2}\prod_{\ell\mid D(T)}F_\ell(T,\ell^{s-n-1})\in\Z,
\]
since \(F_\ell(T,X)\in\Z[X]\).

The condition \(P\nmid\det(2T)\) depends only on \(T\bmod P\Lambda_n\).
The characters of \(\Lambda_n/P\Lambda_n\) are \(T\mapsto e(\tr(TS)/P)\)
with \(S\in\Sym_n(\Z)\). Finite Fourier inversion, as in the proof
of \cite[Theorem~4.1]{BKT18}, gives
\[
 F_s(Z)=\sum_{S\bmod P}\lambda_S\,
      \widetilde E_s^{(n)}(Z+S/P),\qquad
 \lambda_S=\frac{1}{P^{n(n+1)/2}}
 \sum_{\substack{R\bmod P\Lambda_n\\P\nmid\det(2R)}}
                 e(-\tr(RS)/P),
\]
where \(S\) runs over symmetric matrices modulo \(P\).

Let \(\Gamma_0^{(n)}(t)\) denote the subgroup of \(\Gamma_n\) whose
lower left block is divisible by \(t\), and set \(N=P^2\).
For
\(\gamma=\bigl(\begin{smallmatrix}A&B\\C&D\end{smallmatrix}\bigr)
\in\Gamma_0^{(n)}(N)\), put
\[
 u_S=\begin{pmatrix}I_n&S/P\\0&I_n\end{pmatrix},\qquad
 S'\equiv A^{-1}SA^{-t}\pmod P.
\]
Since \(P^2\mid C\) and \(D\equiv A^{-t}\pmod P\), we have
\(u_S\gamma u_{S'}^{-1}\in\Gamma_n\). Hence
\[
 \widetilde E_s^{(n)}|_s u_S\gamma
   =\widetilde E_s^{(n)}|_s u_{S'}.
\]
The substitution \(R\mapsto A^tRA\) permutes the classes in the
sum for \(\lambda_{S'}\) and gives \(\lambda_{S'}=\lambda_S\).
Thus \(F_s\in M_s(\Gamma_0^{(n)}(N);\Z)\).

For the trace to level one we need a lower bound for
\(\ord_2(F_s|_s\gamma)\) uniform in \(\gamma\in\Gamma_n\).
At infinity, Lemmas~\ref{lem:common-den} and~\ref{lem:zeta-two} give
\begin{equation}\label{eq:two-den}
 \ord_2(\widetilde E_s^{(n)})\ge\ord_2(Z_n(s))-\ord_2(Q_s)
 \ge -O_n(\log(2s)),
\end{equation}
since \(\ord_2(\zeta(1-m))=-1-\ord_2(m)\) for even \(m\ge2\).

Suppose \(g\in\Sp_{2n}(\Q)\) and the first \(n\) columns of \(2^a g\)
are integral for some integer \(a\ge0\). For \(H\in M_s(\Gamma_n)\)
with algebraic Fourier coefficients we have
\begin{equation}\label{eq:translation-loss}
 \ord_2(H|_s g)\ge\ord_2(H)-ans .
\end{equation}
By Andrianov and Zhuravlev \cite[Ch.~1, Proposition~3.7]{AZ}, we may write
\[
 g=\gamma\begin{pmatrix}R&B\\0&R^{-t}\end{pmatrix},
 \qquad \gamma\in\Gamma_n.
\]
Since \(2^aR\) is integral, \(\ord_2(\det R)\ge-an\). By modularity,
\begin{align*}
 (H|_s g)(Z)&=(\det R)^s H(RZR^t+BR^t),\\
 a(H|_s g;R^tTR)&=(\det R)^s e\bigl(\tr(TBR^t)\bigr)\,a(H;T).
\end{align*}
This proves \eqref{eq:translation-loss}, since the exponential factor is a root of unity.

For \(\gamma\in\Gamma_n\), \(Pu_S\gamma\) is integral, so we may
take \(g=u_S\gamma\) and \(a=n+2\) in \eqref{eq:translation-loss}.
Since \(P^{n(n+1)/2}\lambda_S\) is an algebraic integer, we deduce
from \eqref{eq:two-den} that
\begin{equation}\label{eq:rho-loss}
 \ord_2(F_s|_s\gamma)\ge -n(n+2)s-O_n(\log(2s)).
\end{equation}

\subsection{Vanishing at the boundary}

Since \(F_s\) has no singular terms, \(\Phi F_s=0\) by \eqref{eq:phi}.
We describe the \(\Gamma_0^{(n)}(N)\)-orbit of this boundary component.

Let \(e_1,\ldots,e_{2n}\) be the standard symplectic basis.
For a modular form \(A\) of weight \(s\) on a congruence subgroup and
a primitive vector \(v=\gamma e_n\), \(\gamma\in\Gamma_n\), write
\(\Phi_v A=0\) if \(\Phi(A|_s\gamma)=0\). Any other completion is
\(\gamma\tau\) with \(\tau e_n=e_n\). Let \(\bar\tau\) denote the action of \(\tau\)
on \(e_n^\perp/\Z e_n\). Factoring out the standard embedding of
\(\bar\tau\) leaves a matrix fixing \(e_n\) and acting trivially on
the quotient. Such a matrix leaves the upper left
\((n-1)\times(n-1)\) block of \(Z\) unchanged and has automorphy
factor \(1\). It therefore preserves the Siegel limit, to which only
indices with last row and column zero contribute. Applying
\cite[Ch.~2, (3.50) and (3.59)]{AZ} to the embedded action gives
\[
 \Phi(A|_s\gamma\tau)=\Phi(A|_s\gamma)|_s\bar\tau .
\]
Thus the vanishing of the limit is independent of the choice of \(\gamma\).

Write \(v=\binom ac\). We claim that if \(t\mid c\), then
\(v=\gamma e_n\) for some \(\gamma\in\Gamma_0^{(n)}(t)\).
If \(c=0\), a unimodular change of basis suffices. Otherwise we may
assume \(c=(g,0,\ldots,0)^t\). Upper translations allow us to add
arbitrary multiples of \(g\) to the entries of \(a\) independently.
We may thus assume \(a_n\ne0\). By primitivity, no prime dividing
\(g\) divides all the entries of \(a\). The Chinese remainder theorem
therefore allows us to choose \(a_1\) in its residue class modulo
\(g\) so that it is coprime to \(\gcd(a_2,\ldots,a_n)\).
A unimodular change of basis now takes \(a\) to the last standard
basis vector of \(\Z^n\) and preserves \(t\mid c\). A lower
translation by a symmetric matrix divisible by \(t\) then takes
\(v\) to \(e_n\), proving the claim.

Thus \(\Phi_v F_s=0\) if \(N\mid c\). We seek a form \(J\) with
\(\Phi_v J=0\) if \(N\nmid c\). For the trace we also need a
congruence for \(J|\gamma\) depending on the entire lower left
block \(C\) of \(\gamma\).
Write \(\Gamma_1^{(n)}(t)\) for the subgroup of \(\Gamma_0^{(n)}(t)\)
whose diagonal blocks are congruent to \(I_n\) modulo \(t\).

\begin{lemma}\label{lem:auxiliary-two}
For some even \(w\ge2\) depending only on \(n\), there exists
\(J\in M_w(\Gamma_1^{(n)}(2N);\Z)\) such that for every
\(\gamma\in\Gamma_n\) with lower left block \(C\),
\[
 J|_w\gamma\equiv\mathbf{1}_{\,N\mid C}\pmod2,\qquad
 \Phi_v J=0\quad\text{if }v=\binom ac\text{ and }N\nmid c .
\]
\end{lemma}

\begin{proof}
We first construct a form \(H\) satisfying both assertions with
\(N\) replaced by \(2\). Let \(\vartheta\) be the theta series of
degree \(n\) attached to the even unimodular lattice \(E_8\).
By Andrianov and Zhuravlev \cite[Ch.~2, Theorem~2.2]{AZ},
\(\vartheta\in M_4(\Gamma_n;\Z)\). Pairing each nonzero tuple with
its negative gives \(\vartheta\equiv1\pmod2\).
For each standard basis vector \(u\) of \(\Z^n\), put
\[
 H_u(Z)=\vartheta(Z)-16\vartheta(Z+uu^t/2),\qquad H=\prod_u H_u .
\]
Translation by \(uu^t/2\) multiplies the coefficient at \(T\) by
\((-1)^{u^tTu}\). It conjugates \(\Gamma_1^{(n)}(4)\) into
\(\Gamma_n\), since the lower left block is divisible by \(4\)
and both diagonal blocks are congruent to \(I_n\) modulo \(4\).
Thus \(H_u\in M_4(\Gamma_1^{(n)}(4);\Z)\).

We show that \(H_u|\gamma\equiv\mathbf1_{\,2\mid u^tC}\pmod2\)
and that \(\Phi(H_u|\gamma)=0\) if the last entry of \(u^tC\) is odd.
For \(y\in\Z^{2n}\), let \(g_y\) be the symplectic transvection
\(g_yX=X+\langle y,X\rangle y/2\), where
\(\langle\binom ac,\binom bd\rangle=a^td-c^tb\).
Translation by \(uu^t/2\) corresponds to \(g_e\) with \(e=\binom u0\).
Since \(\gamma^{-1}g_e\gamma=g_{\gamma^{-1}e}\), we obtain
\[
 H_u|\gamma=\vartheta-16\vartheta|g_y,\qquad
 y=\gamma^{-1}e=\binom\alpha\beta,\quad \beta=-C^tu .
\]
If every entry of \(\beta\) is even, the first \(n\) columns of
\(g_y\) are integral. By \eqref{eq:translation-loss} with \(a=0\),
\(H_u|\gamma\equiv\vartheta\equiv1\pmod2\).

If \(\beta\) has an odd entry, we can choose \(\tau\in\Gamma_{n,0}\)
with \(\tau^{-1}y\equiv\pm e_{2n}\pmod4\). Indeed, the odd entry
of \(\beta\) allows us to make \(\alpha\equiv0\pmod4\) by an upper
translation. Elementary changes of basis then move the odd entry
to the last position and clear the others modulo \(4\). When \(\beta_n\) is odd,
we can choose \(\tau\) to fix \(e_n\).
Now \(g_{\tau^{-1}y}g_{e_{2n}}^{-1}\in\Gamma_n\) by the congruence
modulo \(4\), and on the last symplectic plane \(g_{e_{2n}}\) factors as
\[
 \begin{pmatrix}1&0\\-1/2&1\end{pmatrix}
 =\begin{pmatrix}2&1\\-1&0\end{pmatrix}
  \begin{pmatrix}1/2&-1\\0&2\end{pmatrix}.
\]

Thus, writing \(Z=\bigl(\begin{smallmatrix}Z'&z\\z^t&\tau_0\end{smallmatrix}\bigr)\)
and using the modularity of \(\vartheta\), we obtain
\[
 16(\vartheta|_4g_y\tau)(Z)=
 \vartheta\!\left(\begin{pmatrix} Z'&z/2\\ z^t/2&\tau_0/4-1/2\end{pmatrix}\right).
\]
The right-hand side is congruent to \(1\) modulo \(2\) and has
Siegel limit \(\Phi\vartheta\). Hence \(H_u|\gamma\tau\equiv0\pmod2\)
and \(\Phi(H_u|\gamma\tau)=0\). Since \(\tau\in\Gamma_{n,0}\),
the action of \(\tau^{-1}\) permutes the indices and multiplies
the coefficients by roots of unity. The congruence therefore holds
for \(H_u|\gamma\) as well. If \(\beta_n\) is odd, the vanishing of
the Siegel limit is also preserved, since \(\tau e_n=e_n\).

Taking the product over \(u\) proves both assertions for \(N=2\).
For \(N=2^h\), let \(W=4n\) be the weight of \(H\). To compensate for
possible denominators in the transforms of \(H(2^{m-1}Z)\), put
\(M=hnW+2\) and define
\[
 J_1=H,\qquad J_m=J_{m-1}^M H(2^{m-1}Z)\quad(2\le m\le h),
 \qquad J=J_h.
\]

For \(t=2^{m-1}\) and
\(\gamma=\bigl(\begin{smallmatrix}A&B\\C&D\end{smallmatrix}\bigr)\)
we have
\[
 H(tZ)|_W\gamma=(H|_W\gamma_t)(tZ),\qquad
 \gamma_t=\begin{pmatrix}A&tB\\ C/t&D\end{pmatrix}.
\]
If \(\gamma\in\Gamma_1^{(n)}(2N)\), then
\(\gamma_t\in\Gamma_1^{(n)}(4)\) for every \(m\le h\).
Thus \(J\in M_w(\Gamma_1^{(n)}(2N);\Z)\) for an even weight \(w\)
depending only on \(n\). If \(N\mid C\), each \(C/t\) has
even entries, so \(J|_w\gamma\equiv1\pmod2\).

Suppose that \(N\nmid C\), and let \(r<h\) be maximal with
\(2^r\mid C\). For \(1\le m\le r\), the factors
\(H(2^{m-1}Z)|_W\gamma\) are congruent to \(1\) modulo \(2\).
At \(m=r+1\), the matrix \(C/2^r\) has an odd entry, whence
\(\ord_2(J_{r+1}|\gamma)\ge1\). For \(m>r+1\), both
\(2^m\gamma_t\) and \(2^m g_e\gamma_t\) are integral. Applying
\eqref{eq:translation-loss} to the two terms of each \(H_u\) gives
\(\ord_2(H(2^{m-1}Z)|_W\gamma)\ge-mnW\).
Induction on \(m\) now gives
\(\ord_2(J_m|\gamma)\ge M-mnW\ge2\).

Finally, suppose that \(2^r\mid c\) but \(2^{r+1}\nmid c\) for some
\(r<h\). By the completion argument above, we may choose
\(\gamma\in\Gamma_0^{(n)}(2^r)\) with \(\gamma e_n=v\).
The last column of \(C/2^r\) then has an odd entry, so the factor
\(H(2^rZ)|_W\gamma\) has zero Siegel limit. It follows that
\(\Phi_v J=0\), as required.
\end{proof}

\subsection{Trace and interpolation}

\begin{proof}[Proof of Proposition~\ref{prop:two-high}]
Let \(J\) be the form of weight \(w\) given by
Lemma~\ref{lem:auxiliary-two}. For \(j\ge1\) with \(s=k-wj>n+1\), set
\[
 G_j=\operatorname{Tr}(F_sJ^j)=\sum_{\gamma\in\Gamma_1^{(n)}(2N)\backslash\Gamma_n}
             (F_sJ^j)|_k\gamma .
\]

For \(v=\gamma e_n=\binom ac\), we have \(\Phi_v F_s=0\) if
\(N\mid c\) and \(\Phi_v J=0\) otherwise. Thus every summand has
zero Siegel limit, and \(G_j\in S_k(\Gamma_n)\) by
\cite[Ch.~2, (3.67)]{AZ}. Since \(F_sJ^j\) has integral Fourier
coefficients, the \(q\)-expansion principle at any odd prime shows
that \(G_j\) has rational Fourier coefficients
\cite[proof of Proposition~2.2]{BKT18}.

For \(N\nmid C\), Lemma~\ref{lem:auxiliary-two} gives
\(\ord_2((J|\gamma)^j)\ge j\). To compensate for the term
\(n(n+2)s\) in \eqref{eq:rho-loss} while retaining sufficiently
many consecutive values of \(j\) for interpolation, put
\[
 \delta=\frac{1}{16n(n+2)w},\qquad
 d=\left\lfloor\frac{\delta k}{2w}\right\rfloor .
\]
Choose \(d\) consecutive integers \(j\) with
\(\delta k\le s=k-wj\le2\delta k\), which is possible since the
interval for \(j\) has length \(\delta k/w\). For sufficiently large
\(k\), we have \(s-n-1\ge d\) and \(j\ge k/(2w)\). Hence for \(N\nmid C\),
\[
 \ord_2\bigl((F_sJ^j)|_k\gamma\bigr)
 \ge j-n(n+2)s-O_n(\log(2s))\ge d .
\]

For \(\gamma\in\Gamma_0^{(n)}(N)\) the summand is \(F_s(J|\gamma)^j\).
By normality of the principal congruence subgroup of level \(2N\),
\(J|\gamma\) is invariant under translations by \(2N\Sym_n(\Z)\).
Thus all Fourier indices lie in \((2N)^{-1}\Lambda_n^{\ge0}\).

Fix \(T\in\Lambda_n^+\) with \(P\nmid\det(2T)\).
As \(s-n-1\ge d\), the local factor at \(2\) in
\eqref{eq:eisenstein-full-rank}, if present, is congruent to \(1\)
modulo \(2^d\). Expanding the remaining local polynomials expresses
\(a(F_s;T)\) modulo \(2^d\) as a finite integral linear combination
of powers \(a^{s-n-1}\), where the odd integers \(a\) and their
coefficients depend only on \(T\). For each such \(a\), we have
\[
 a^{s-n-1}(J|\gamma)^j
 =a^{k-n-1}\bigl(a^{-w}(J|\gamma)\bigr)^j,\qquad
 a^{-w}(J|\gamma)\equiv1\pmod2.
\]
The coefficients \(c_j\) in Lemma~\ref{lem:interpolate} are independent
of \(a,T,\gamma\). Summing over \(T\) with weights \(e(\tr(TZ))\), we obtain
\[
 \sum_j c_j F_{k-wj}(J|\gamma)^j\equiv F_k\pmod{2^d}
\]
for every \(\gamma\in\Gamma_0^{(n)}(N)\).
There are \(I=[\Gamma_0^{(n)}(N):\Gamma_1^{(n)}(2N)]\) such cosets
in the trace. Since the other cosets contribute zero modulo \(2^d\),
we conclude that
\[
 \sum_j c_jG_j\equiv I F_k\pmod{2^d}.
\]
Dividing by \(I\) gives a cusp form \(G=I^{-1}\sum_j c_jG_j\) with
\(\ord_2(G-F_k)\ge d-\ord_2(I)\). As \(I\) depends only on \(n\),
the right-hand side is at least \(\lfloor\eta_n k\rfloor\) for
\(\eta_n=\delta/(4w)\) and all sufficiently large \(k\).
The integrality of \(F_k\) now implies \(G\in S_k(\Gamma_n;\Z_{(2)})\).
The desired congruence follows since \(a(F_k;T)=a(\widetilde E_k^{(n)};T)\)
whenever \(\ord_2(\det T)\le1\).
\end{proof}

\subsection{Proof of Theorem~\ref{thm:odd-degrees}(ii)}
By Proposition~\ref{prop:two-high} and Lemma~\ref{lem:unfolding}, it
suffices to show
\[
 \ord_2\bigl(a(\widetilde E_k^{(n)};T)\bigr)<\lfloor\eta_n k\rfloor.
\]
Put \(D=D(T)\) and \(v=k-(n+1)/2\). The local factor at \(2\)
in \eqref{eq:eisenstein-full-rank}, if present, is odd.
Since the odd part of \(D\) is squarefree, \(\ord_\ell(D)=1\) for
every odd prime \(\ell\mid D\). Katsurada's functional equation \cite[Theorem~3.2]{Kat99}, in the normalization of
\cite[Theorem~2.5, (2.4)]{NT17}, therefore takes the form
\[
 F_\ell(T,\ell^{-n-1}X^{-1})
 =\eta_\ell(T)(\ell^{(n+1)/2}X)^{-1}F_\ell(T,X),
 \qquad \eta_\ell(T)\in\{\pm1\}.
\]
Since \(F_\ell(T,0)=1\), the lowest exponents of \(X\) on the two sides
are \(-\deg F_\ell\) and \(-1\), respectively. Thus \(F_\ell\) is
linear, and comparison of the coefficients of \(X^{-1}\) gives
\[
 F_\ell(T,X)=1+\eta_\ell(T)\ell^{(n+1)/2}X,\qquad
 F_\ell(T,\ell^{k-n-1})=1+\eta_\ell(T)\ell^v .
\]
To bound the valuation uniformly in the sign \(\eta_\ell(T)\), write
\(v=2^r b\) with \(b\) odd. Then
\(\ord_2(\ell^{2b}-1)=\ord_2(\ell^2-1)\). In the factorization of
\(\ell^{2v}-1\), each of the remaining factors
\(\ell^{2^{i+1}b}+1\), \(0\le i<r\), has \(2\)-adic valuation \(1\)
since \(\ell^2\equiv1\pmod8\). Hence
\[
 \ord_2(1+\eta_\ell(T)\ell^v)
 \le\ord_2(\ell^{2v}-1)=\ord_2(\ell^2-1)+\ord_2(v)
 \le\frac{2\log\ell+\log k}{\log2}.
\]
There are at most \(\sqrt k\) primes below \(\sqrt k\) and at most
\(2\log D/\log k\) prime divisors \(\ell\mid D\) with \(\ell\ge\sqrt k\).
Summing over the odd primes dividing \(D\) and including the factor
\(2^{(n+1)/2}\) in \eqref{eq:eisenstein-full-rank}, we obtain
\[
 \ord_2\bigl(a(\widetilde E_k^{(n)};T)\bigr)
 \le\frac{n+1}{2}+\frac{4\log D+\sqrt k\log k}{\log2}.
\]

With \(c'_n=\eta_n(\log2)/10\), the hypothesis \eqref{eq:odd-deg-n}
gives \(\log D\le c'_n k+(n-1)\log2\). Substituting in the preceding
estimate, we find that the valuation is at most
\(\tfrac25\eta_n k+O_n(\sqrt k\log k)\), which is strictly less than
\(\lfloor\eta_n k\rfloor\) for all sufficiently large \(k\). \qed

\section*{Declaration of AI use}

The central idea underlying our approach is our own. We first established our nonvanishing result in the case \(n=1\). With the assistance of ChatGPT (OpenAI), we then extended our ideas to the case \(n>1\).

ChatGPT was also used to explore proof strategies, check calculations, and revise the exposition. The authors take full responsibility for the mathematical content of this paper, including all results and proofs.


\begin{thebibliography}{10}
\hypersetup{urlcolor=black}

\bibitem{ADE26}
\begingroup\raggedright
\bgroup{}N.~Andersen\egroup{}, \bgroup{}E.~Donahey\egroup{}, and \bgroup{}D.~Ellingford\egroup{},
{Explicit nonvanishing of Poincar\'e series},
\href{https://arxiv.org/abs/2612.25054v1}{arXiv:2612.25054v1}, 2026.
\par\endgroup

\bibitem{AZ}
\bgroup{}A.~N. Andrianov\egroup{} and \bgroup{}V.~G. Zhuravlev\egroup{},
\href{https://doi.org/10.1090/mmono/145}{\emph{{Modular Forms and Hecke Operators}}},
translated by N.~Koblitz, \emph{Transl. Math. Monogr.} \textbf{145},
American Mathematical Society, Providence, RI, 1995.

\bibitem{BKT18}
\begingroup\raggedright
\bgroup{}S.~B\"ocherer\egroup{}, \bgroup{}T.~Kikuta\egroup{}, and \bgroup{}S.~Takemori\egroup{},
\href{https://doi.org/10.4153/CJM-2017-014-0}{{Weights of the mod \(p\) kernels of theta operators}},
\mbox{\emph{Canad. J. Math.}} \textbf{70} no.~2 (2018), 241--264.
\par\endgroup

\bibitem{BN07}
\bgroup{}S.~B\"ocherer\egroup{} and \bgroup{}S.~Nagaoka\egroup{},
{On mod \(p\) properties of Siegel modular forms},
\emph{Math. Ann.} \textbf{338} no.~2 (2007), 421--433.

\bibitem{CK}
\bgroup{}N.~Carmichael\egroup{} and \bgroup{}N.~Kimmel\egroup{},
{Non-vanishing of Poincar\'e series on average},
\emph{Mathematika} \textbf{72} no.~2 (2026), e70074.

\bibitem{Das26}
\begingroup\raggedright
\bgroup{}S.~Das\egroup{},
{\(L^\infty\)-sizes of the spaces Siegel cusp forms of degree \(n\) via Poincar\'e series},
\href{https://arxiv.org/abs/2406.19335v2}{arXiv:2406.19335v2},~2026.
\par\endgroup

\bibitem{DG}
\bgroup{}S.~Das\egroup{} and \bgroup{}S.~Ganguly\egroup{},
{Nonvanishing of Poincar\'e series on average},
\emph{Int. J. Number Theory} \textbf{9} no.~1 (2013), 1--8.

\bibitem{DS12}
\bgroup{}S.~Das\egroup{} and \bgroup{}J.~Sengupta\egroup{},
{Nonvanishing of Siegel Poincar\'e series},
\emph{Math. Z.} \textbf{272} no.~3--4 (2012), 869--883.

\bibitem{Davenport}
\begingroup\raggedright
\bgroup{}H.~Davenport\egroup{}, \emph{{Multiplicative Number Theory}},
2nd ed., revised by H.~L. Montgomery, \mbox{\emph{Grad. Texts in Math.}} \textbf{74},
Springer-Verlag, New~York, 1980.
\par\endgroup

\bibitem{DS}
\bgroup{}F.~Diamond\egroup{} and \bgroup{}J.~Shurman\egroup{},
\emph{{A First Course in Modular Forms}},
\mbox{\emph{Grad. Texts in Math.}} \textbf{228}, Springer, New~York, 2005.

\bibitem{Iwaniec}
\bgroup{}H.~Iwaniec\egroup{}, \emph{{Topics in Classical Automorphic Forms}},
\emph{Grad. Stud. Math.} \textbf{17},
American Mathematical Society, Providence, RI, 1997.

\bibitem{Kat99}
\bgroup{}H.~Katsurada\egroup{}, {An explicit formula for Siegel series},
\emph{Amer. J. Math.} \textbf{121} no.~2 (1999), 415--452.

\bibitem{Kimmel}
\begingroup\raggedright
\bgroup{}N.~Kimmel\egroup{}, {Vanishing of Poincar\'e series for congruence subgroups},
\emph{Hardy-Ramanujan J.} \mbox{\textbf{47} (2024), 35--43.}
\par\endgroup

\bibitem{Klingen}
\bgroup{}H.~Klingen\egroup{}, \emph{{Introductory Lectures on Siegel Modular Forms}},
\emph{Cambridge Stud. Adv. Math.} \textbf{20},
Cambridge University Press, Cambridge, 1990.

\bibitem{KST11}
\bgroup{}E.~Kowalski\egroup{}, \bgroup{}A.~Saha\egroup{}, and \bgroup{}J.~Tsimerman\egroup{},
{A note on Fourier coefficients of Poincar\'e series},
\emph{Mathematika} \textbf{57} no.~1 (2011), 31--40.

\bibitem{Lehmer}
\bgroup{}D.~H. Lehmer\egroup{}, {The vanishing of Ramanujan's function \(\tau(n)\)},
\emph{Duke Math. J.} \textbf{14} no.~2 (1947), 429--433.

\bibitem{LehnerPoincare}
\bgroup{}J.~Lehner\egroup{}, {On the non-vanishing of Poincar\'e series},
\emph{Proc. Edinburgh Math. Soc. (2)} \textbf{23} no.~2 (1980), 225--228.

\bibitem{Mozzochi}
\bgroup{}C.~J. Mozzochi\egroup{}, {On the non-vanishing of Poincar\'e series},
\emph{Proc. Edinburgh Math. Soc. (2)} \textbf{32} no.~1 (1989), 131--137.

\bibitem{NT17}
\begingroup\raggedright
\bgroup{}S.~Nagaoka\egroup{} and \bgroup{}S.~Takemori\egroup{},
{On the mod \(p\) kernel of the theta operator and Eisenstein series},
\mbox{\emph{J. Number Theory}} \textbf{188} (2018), 281--298.
\par\endgroup

\bibitem{NewTho21}
\bgroup{}J.~Newton\egroup{} and \bgroup{}J.~A. Thorne\egroup{},
\href{https://doi.org/10.1007/s10240-021-00127-3}{{Symmetric power functoriality for holomorphic modular forms}},
\emph{Publ. Math. Inst. Hautes \'Etudes Sci.} \textbf{134} (2021), 1--116.

\bibitem{Rankin}
\bgroup{}R.~A. Rankin\egroup{}, {The vanishing of Poincar\'e series},
\emph{Proc. Edinburgh Math. Soc. (2)} \textbf{23} no.~2 (1980), 151--161.

\bibitem{Serre73}
\bgroup{}J.-P.~Serre\egroup{},
\href{https://doi.org/10.1007/978-3-540-37802-0_4}{{Formes modulaires et fonctions z\^eta \(p\)-adiques}},
in \emph{Modular Functions of One Variable III} (W.~Kuyk and J.-P.~Serre, eds.),
\emph{Lecture Notes in Math.} \textbf{350},
Springer-Verlag, Berlin, 1973, pp.~191--268.

\bibitem{Shimura97}
\bgroup{}G.~Shimura\egroup{}, \emph{{Euler Products and Eisenstein Series}},
\emph{CBMS Reg. Conf. Ser. Math.} \textbf{93},
American \mbox{Mathematical} Society, Providence, RI, 1997.

\bibitem{Sie64}
\bgroup{}C.~L. Siegel\egroup{},
\href{https://gymarkiv.sdu.dk/MFM/kdvs/mfm\%2030-39/mfm-34-6.pdf}{{\"Uber die Fourierschen Koeffizienten der Eisensteinschen Reihen}},
\emph{Mat. Fys. Medd. Dan. Vid. Selsk.} \textbf{34} no.~6 (1964), 1--20.

\bibitem{Washington}
\bgroup{}L.~C. Washington\egroup{}, \emph{{Introduction to Cyclotomic Fields}},
\mbox{\emph{Grad. Texts in Math.}} \textbf{83}, Springer-Verlag, New~York, 1982.

\end{thebibliography}
\end{document}